\documentclass{amsart}
\usepackage{amsmath}
\usepackage{amsfonts}
\usepackage{amssymb}
\newcommand{\R}{{\mathbb R}}

\newcommand{\Cpad}{C_{\mathrm{pad}}}
\usepackage{enumerate}

\usepackage{xcolor}
\definecolor{brightblue}{RGB}{0,150,255}
\definecolor{brightgreen}{RGB}{0,200,60}
\definecolor{brightorange}{RGB}{255,140,0}

\usepackage[numbers,sort&compress]{natbib}

\usepackage{graphicx}
\usepackage{float}
\usepackage{subfigure}
\usepackage{tikz}

\usepackage[colorlinks=false,
  linkbordercolor={1 0 0},
  citebordercolor={0 1 0},
  urlbordercolor={0 0 1},
  pdfborder={0 0 1.5}
]{hyperref}
\usepackage{cleveref}

\usepackage[margin=1.18in]{geometry}
\usepackage{microtype}
\microtypesetup{expansion=false}

\newtheorem{theorem}{Theorem}[section]
\newtheorem{lemma}[theorem]{Lemma}
\newtheorem{corollary}[theorem]{Corollary}
\newtheorem{definition}[theorem]{Definition}

\newtheorem{remark}[theorem]{Remark}

\newtheorem{proposition}[theorem]{Proposition}

\numberwithin{equation}{section}
\allowdisplaybreaks

\renewcommand{\Cap}{\operatorname{Cap}}
\newcommand{\supp}{\operatorname{supp}}
\newcommand{\dist}{\operatorname{dist}}
\newcommand{\diam}{\operatorname{diam}}
\newcommand{\sgn}{\operatorname{sgn}}
\newcommand{\gen}{\operatorname{gen}}
\newcommand{\sphere}{\mathbb S}
\newcommand{\tr}{\operatorname{tr}}

\begin{document}

\title[Higher-order isocapacitary inequalities]{Higher-order isocapacitary inequalities for the $p$-Laplacian on graphs}

\author{Lili Wang}
\address{Lili Wang: School of Mathematics and Statistics, Key Laboratory of Analytical Mathematics and Applications (Ministry of Education), Fujian Key Laboratory of Analytical Mathematics and Applications (FJKLAMA), Fujian Normal University, Fuzhou 350117, China}
\email{\href{mailto:liliwang@fjnu.edu.cn}{liliwang@fjnu.edu.cn}}

\author{Tao Wang}
\address{Tao Wang: Beijing International Center for Mathematical Research, Peking University, Beijing 100871, China}
\email{\href{mailto:taowang25@pku.edu.cn}{taowang25@pku.edu.cn}}

\date{\today}

\begin{abstract}
For $1<p<\infty$, we compare the genus variational eigenvalues of the graph $p$-Laplacian with $k$-way $p$-isocapacitary constants. Under Dirichlet boundary conditions, we establish a two-sided comparison at the same variational level, with lower-bound factor $k^{-\beta_p}$, where $\beta_p=\max\{2+2p,1+5p/2\}$. Comparison with the eigenvalue at index $\lfloor3k/2\rfloor$ gives a lower bound with factor $k^{-p}$, provided $\lfloor3k/2\rfloor\le|\Omega|$. We further establish the corresponding Steklov estimates, comparing the $k$-th positive variational level with the $(k+1)$-way Dirichlet--Steklov $p$-isocapacitary constant. 
\end{abstract}

\maketitle

\section{Introduction}\label{sec:introduction}

For the normalized graph $p$-Laplacian, $1<p<\infty$, the first Dirichlet eigenvalue satisfies 
\[
 c(p)h^p \le \lambda^D_{1,p} \le h,
\]
where $h$ is the Dirichlet Cheeger constant \cite{KellerMugnolo}. For small $h$, the two bounds differ by a factor of order $h^{1-p}$. In terms of the Dirichlet $p$-isocapacitary constant $\alpha^D_p$, the estimates in \cite{HuaMunchWang,HuaWang2026} give 
\[
 c(p)\alpha^D_p\le\lambda^D_{1,p}\le\alpha^D_p.
\]
Both bounds are linear in $\alpha^D_p$. We study the corresponding estimates for higher Dirichlet and Steklov eigenvalues.

In the continuum, the corresponding estimates for the first Dirichlet eigenvalue follow from Maz'ya's capacitary criteria for Sobolev inequalities \cite{Mazya,MazyaIntegral2009}. Grigor'yan \cite{GrigoryanCapacity1999} presented the Dirichlet estimates on Riemannian domains and explained how they recover the Cheeger lower bound. For the Steklov problem on compact manifolds with boundary, Hua and Shen \cite{HuaShen} obtained two-sided isocapacitary bounds for the first nontrivial eigenvalue in the linear case. Wang and Wang \cite{WangWang2026} established corresponding bounds for the first nontrivial Steklov and Neumann eigenvalues of the $p$-Laplacian. On graphs, Hua, M\"unch and Wang \cite{HuaMunchWang} established first-order isocapacitary estimates for the Dirichlet, Neumann and Steklov problems when $p=2$. Hua and Wang \cite{HuaWang2026} extended these estimates to $1<p<\infty$, with constants depending only on $p$.

Disjoint capacitors give upper bounds for higher eigenvalues \cite{GrigorNetrusovYau}. For the lower bound, one seeks $k$ disjoint sets whose first eigenvalues are controlled by the $k$-th eigenvalue  of the domain. Such a construction is used to prove the higher-order Cheeger inequalities of Lee, Oveis Gharan and Trevisan \cite{LeeOveisTrevisan} on graphs and Miclo \cite{MicloHyperboundedness} on manifolds. Liu \cite{LiuMultiwayDualCheeger} studied dual Cheeger constants at the upper end of the normalized graph spectrum.  For earlier isoperimetric estimates on graphs and manifolds, see Chung, Grigor'yan and Yau \cite{ChungGrigorYau}. 

For the graph $p$-Laplacian, Tudisco and Hein \cite{TudiscoHein} obtained lower bounds involving the number of strong nodal domains of an eigenfunction. For $p\geq 2$, Zhang \cite{ZhangHomological} obtained a lower bound in terms of $k$ and the $k$-way Cheeger constant, independent of the number of nodal domains. Zhang's lower and upper bounds involve $h_k^p$ and $h_k$, respectively.

For the Steklov problem on finite graphs, Hua, Huang and Wang \cite{HuaHuangWang2017} estimated the first nontrivial eigenvalue of the Dirichlet-to-Neumann operator. Hassannezhad and Miclo \cite{HassannezhadMiclo} proved higher-order Cheeger--Steklov inequalities on graphs and Riemannian manifolds. Their proof uses an intermediate comparison with the Dirichlet--Steklov connectivity spectrum. For these Cheeger--Steklov estimates, Colbois, Girouard, Gordon and Sher \cite[Open Question~6.6]{CGGS2024} asked whether the dependence on $k$ in the higher-order Cheeger lower bound can be removed. 

For $p=2$, Hua, M\"unch and Wang \cite{HuaMunchWang} obtained two-sided capacitary estimates for higher Dirichlet and Steklov eigenvalues, with a factor $k^{-6}$ in the lower bound. We extend these estimates to $1<p<\infty$. Both bounds are linear in the corresponding multiway $p$-isocapacitary constant. At the same index, the lower bound contains the factor $k^{-\beta_p}$, where
$\beta_p=\max\{2+2p,1+5p/2\}$. For the same $k$-way constant, we obtain a lower bound
with factor $k^{-p}$ for the eigenvalue at index $\lfloor3k/2\rfloor$.

Other work on graph $p$-Laplacians treats cut-off adjacency eigenvalues \cite{GeLiuZhang}, homological eigenvalues \cite{ZhangHomological}, and nodal domains \cite{DeiddaPuttiTudisco,DeiddaTudiscoZhang}. For the continuum $p$-Laplacian, Degiovanni and Mazzoleni \cite{DegiovanniMazzoleni} studied higher variational eigenvalues for sign-changing capacitary measures, including spectral optimization and continuity under $\gamma$-convergence.

Throughout, $1<p<\infty$, and $G=(V,E,w,m)$ denotes a finite connected graph with positive edge and vertex weights. Let $\Omega\subsetneq V$ be a nonempty connected set. Write $\delta\Omega$ for its exterior vertex boundary, and set $\bar{\Omega}=\Omega\cup\delta\Omega$. For $1\le k\le|\Omega|$, let $\lambda^D_{k,p}(\Omega)$ denote the $k$-th genus variational eigenvalue of the Dirichlet $p$-Laplacian on functions vanishing on $\delta\Omega$. For a nonempty set $A\subset\Omega$, let $\alpha^D_p(A)$ denote the Dirichlet $p$-isocapacitary constant of $A$ relative to $\Omega$, as defined in Section~\ref{sec:prelim}. Define the $k$-way Dirichlet $p$-isocapacitary constant by 
\begin{equation}\label{eq:Gamma-intro}
 \Gamma^D_{k,p}(\Omega):=\min_{\substack{A_1,\ldots,A_k\subset\Omega\\
 A_i\ne\emptyset,\ A_i\cap A_\ell=\emptyset\
       (1\le i<\ell\le k)}}
 \max_{1\le i\le k}\alpha^D_p(A_i) 
\end{equation}
and set
\begin{equation}\label{eq:beta}
 \beta_p=
 \begin{cases}
  2+2p, & 1<p\le2,\\[1mm]
  1+\dfrac{5p}{2}, & 2< p<\infty.
 \end{cases}
\end{equation}

\begin{theorem}\label{thm:intro-main}
There is a constant $c(p)>0$, depending only on $p$, such that for every $1\le k\le|\Omega|$,
\begin{equation}\label{eq:intro-main}
 c(p)k^{-\beta_p}\Gamma^D_{k,p}(\Omega)
 \le \lambda^D_{k,p}(\Omega)
 \le 2^{p-1}\Gamma^D_{k,p}(\Omega).
\end{equation}
\end{theorem}
For $k=1$, Proposition~\ref{prop:first-capacity} gives explicit constants for the first-order comparison. For $p=2$, we have $\beta_2=6$, as in \cite[(6.1)]{HuaMunchWang}. We now increase the spectral index while keeping $k$ fixed in \eqref{eq:Gamma-intro}. 

\begin{theorem}\label{thm:intro-over}
For every integer $k\ge1$ such that
$\lfloor3k/2\rfloor\le|\Omega|$,
\begin{equation}\label{eq:intro-over}
 \Gamma^D_{k,p}(\Omega)
 \le C(p)k^p\lambda^D_{\lfloor3k/2\rfloor,p}(\Omega),
\end{equation}
where $C(p)>0$ depends only on $p$.
\end{theorem}

For the Steklov problem, we work on the graph $G_\Omega$ introduced in Section~\ref{sec:prelim}. Assume that $\Omega$ is connected and that $|\delta\Omega|\ge2$. Let $\tau_{j,p}(\Omega)$ denote the $j$-th genus min--max value of the $p$-Dirichlet-to-Neumann energy \eqref{eq:steklov-energy}. Constants give $\tau_{1,p}(\Omega)=0$. We index the positive variational levels by
\[
 \sigma_{k,p}(\Omega):=\tau_{k+1,p}(\Omega),
 \qquad 1\le k\le|\delta\Omega|-1.
\]
Let $\Gamma^S_{j,p}(\Omega)$ be the $j$-way Dirichlet--Steklov $p$-isocapacitary constant from Section~\ref{sec:steklov}. 

\begin{theorem}\label{thm:intro-steklov}
For every $1\le k\le|\delta\Omega|-1$,
\begin{equation}\label{eq:intro-steklov}
 c(p)(k+1)^{-\beta_p}\Gamma^S_{k+1,p}(\Omega)
 \le \sigma_{k,p}(\Omega)
 \le 2^{p-1}\Gamma^S_{k+1,p}(\Omega).
\end{equation}
Moreover, for every integer $j\ge1$ such that
$\lfloor3j/2\rfloor\le|\delta\Omega|$,
\begin{equation}\label{eq:intro-steklov-over}
 \Gamma^S_{j,p}(\Omega)
 \le C(p)j^p\tau_{\lfloor3j/2\rfloor,p}(\Omega),
\end{equation}
where $c(p)>0$ and $C(p)>0$ depend only on $p$.
\end{theorem}
For $p=2$, \eqref{eq:intro-steklov} recovers \cite[Theorem~1.10]{HuaMunchWang} up to an absolute constant, since $k\leq k+1 \leq 2k$. 

\begin{remark}\label{rem:cheeger-comparison}
Let $h_k^D(\Omega)$ be the $k$-way Dirichlet Cheeger constant and $D_\Omega$ the maximal weighted degree relative to $m$, as in Section~\ref{sec:prelim}. By \eqref{eq:cheeger-capacity-comparison}, Theorem \ref{thm:intro-main} implies 
\begin{equation}\label{eq:cheeger-consequence}
 c(p)D_\Omega^{1-p}k^{-\beta_p}
 \left(h_k^D(\Omega)\right)^p
 \le \lambda^D_{k,p}(\Omega)
 \le 2^{p-1}h_k^D(\Omega).
\end{equation}
For the normalized $p$-Laplacian on a finite simple graph without isolated vertices,  Zhang \cite[Theorem~1.4]{ZhangHomological} proved that,  for $p\ge2$,
\[
 c(p)k^{-2p}h_k(G)^p
 \le \lambda_{k,p}(G)
 \le 2^{p-1}h_k(G),
 \qquad 1\le k\le|V(G)|.
\]
Here $\lambda_{k,p}(G)$ denotes the genus min--max value,
written as $\lambda_k^-(\Delta_p)$ in \cite{ZhangHomological}.
In particular, $\lambda_{1,p}(G)=0$. The constant $h_k(G)$ is the minimum of $\max\limits_{1\le i\le k}|\partial P_i|/\operatorname{vol}(P_i)$ over $k$ pairwise disjoint nonempty subsets $P_1,\ldots,P_k\subset V(G)$. We use the edge boundary $\partial P$ and the degree volume $\operatorname{vol}(P)=\sum\limits_{x\in P}\deg_G(x)$. 
\end{remark}

\begin{remark}\label{rem:cheeger-oversampling}
For $\lfloor3k/2\rfloor\le|\Omega|$, combining
\eqref{eq:cheeger-capacity-comparison} and \eqref{eq:intro-over} yields
\begin{equation}\label{eq:cheeger-oversampling}
 c(p)D_\Omega^{1-p}k^{-p}
 \left(h_k^D(\Omega)\right)^p
 \le\lambda^D_{\lfloor3k/2\rfloor,p}(\Omega).
\end{equation}
Related index shifts occur in linear higher-order estimates
\cite{LeeOveisTrevisan,HassannezhadMiclo}.
\end{remark}
 
To prove the lower bounds, we seek $k$ functions with disjoint supports and controlled Rayleigh quotients. A trial set of genus at least $d$ need not contain the unit sphere of a $d$-dimensional subspace. By Lemma~\ref{lem:orthogonal-selection}, we can select $d$ orthonormal vectors in its image under the Mazur map. Their preimages satisfy the energy bound of the trial set. The isotropy identity bounds the mass of sets of small diameter in the directional image. This allows us to construct the desired functions using padded partitions and radial cutoffs. Since each localized function has mass bounded below, we use the total energy estimate and lower mass bounds to select $k$ of these functions with controlled Rayleigh quotients. A first-order capacitary comparison then gives the Dirichlet bound. For Steklov, we use $p$-harmonic extensions and a localized coarea estimate with boundary mass.

The paper is organized as follows. Section~\ref{sec:prelim} gives the variational and capacitary preliminaries. In Section~\ref{sec:reduction}, we develop the partition tools and prove the localization estimates. Sections~\ref{sec:reduction-proof} and~\ref{sec:steklov} are treated to the Dirichlet and Steklov problems, respectively.

\section{Preliminaries and capacitary estimates}\label{sec:prelim}

\subsection{Weighted graphs and Dirichlet regions}

Let $G=(V,E,w,m)$ be a finite connected undirected weighted graph. The edge weighted function $w:V\times V\to[0,\infty)$ satisfies $w_{xy}=w_{yx}$, $w_{xx}=0$, and $w_{xy}>0$ if and only if $\{x,y\}\in E$. Let $m:V\to(0,\infty)$ is a vertex measure. For $P\subset V$, write $m(P)=\sum_{x\in P}m(x)$. For $A,C\subset V$, set
\[
 E(A,C):=\left\{\{x,y\}\in E:(x\in A,\ y\in C)
          \text{ or }(x\in C,\ y\in A)\right\}.
\]

Fix a nonempty connected subset $\Omega\subsetneq V$, called the Dirichlet region. Its exterior boundary is  
\[
\delta\Omega:=\{y\in V\setminus\Omega:\exists \, x\in\Omega \text{ with } x\sim y\},
\]
and put $\overline{\Omega}=\Omega\cup\delta\Omega$. Following the standard convention for graph domains \cite{HuaMunchWang}, we work with
\[
 G_\Omega= (\overline{\Omega},E(\Omega,\overline{\Omega}),w,m).
\]
The edges of $G_\Omega$ are those of $G$ with at least one endpoint in $\Omega$.

For $1<p<\infty$ and $u:\overline{\Omega}\to\R$, define the $p$-energy
\begin{equation}\label{eq:energy}
 \mathcal{E}_p^\Omega(u):=
 \sum_{\{x,y\}\in E(\Omega,\overline{\Omega})}w_{xy}|u(x)-u(y)|^p.
\end{equation}
This convention agrees with the unoriented-edge energy in \cite[Section~2]{HuaMunchWang} and with the $p$-energy in \cite[(9)]{HuaWang2026}. The associated $p$-Laplacian is
\begin{equation}\label{eq:p-laplacian}
 \Delta_p^\Omega u(x):=\frac{1}{m(x)}\sum_{\substack{y\in\overline{\Omega}\\\{x,y\}\in E(\Omega,\overline{\Omega})}}
 w_{xy}|u(y)-u(x)|^{p-2}\left(u(y)-u(x)\right),
 \qquad x\in\Omega.
\end{equation}
With this sign convention, a Dirichlet eigenfunction satisfies $-\Delta_p^\Omega u=\lambda |u|^{p-2}u$ in $\Omega$.

Let
\[
\R^{\overline{\Omega}}_0:=\{u:\overline{\Omega}\to\R:u(x)=0\ \text{for all }x\in\delta\Omega\},
\]
normed by
\[
\|u\|_{p,\Omega}:=\left(\sum_{x\in\Omega}m(x)|u(x)|^p\right)^{1/p}.
\]
The superscript $D$ indicates Dirichlet boundary conditions, i.e., vanishing on $\delta\Omega$. 
We exclude the degenerate case $\delta\Omega=\emptyset$, which can not occur under the standing assumption $\Omega\subsetneq V$ and $\Omega$ is connected.
For a nonempty set $A\subset\Omega$, its first Dirichlet eigenvalue is defined by
\begin{equation}\label{eq:first-subset}
 \lambda^D_{1,p}(A):=
 \inf_{\substack{u\in\R^{\overline{\Omega}}_0\setminus\{0\}\\ \supp u\subset A}}
 \frac{\mathcal{E}_p^\Omega(u)}{\|u\|_{p,\Omega}^p}.
\end{equation}
Here $u$ vanishes on $\overline\Omega\setminus A$, and its energy is computed on $G_\Omega$.

\subsection{Genus eigenvalues and multiway isocapacitary constants}

Let
\[
 \sphere_{p,\Omega}:=\{u\in\R^{\overline{\Omega}}_0:\|u\|_{p,\Omega}=1\}.
\]
We recall the Krasnosel'skii genus and its standard properties; see \cite[Chapter~II, \S5]{Struwe2008} and \cite{Krasnoselskii}.

\begin{definition}\label{def:genus}
Let $X$ be a real Banach space, and let
\[
 \Sigma(X):= \left\{\mathcal A\subset X\setminus\{0\}:\mathcal A\ \text{is compact and } \mathcal A=-\mathcal A \right\}.
\]
For a nonempty $\mathcal A\in\Sigma(X)$, $\gen(\mathcal A)$ is the least integer $r\ge1$
for which there exists a continuous odd map
\[
 \varphi:\mathcal A\longrightarrow\sphere^{r-1}.
\]
If no such integer exists, we set $\gen(\mathcal A)=\infty$. We also adopt the convention $\gen(\emptyset)=0$. 
\end{definition}

Equivalently, $\gen(\mathcal A)$ is the least integer $r\ge1$ for which there exists a continuous odd map
\[
 \mathcal A\longrightarrow\R^r\setminus\{0\}.
\]
Indeed, the two formulations are related by radial projection onto $\sphere^{r-1}$.

\begin{proposition}\label{prop:genus-properties}
The genus satisfies the following properties.
\begin{enumerate}
 \item For every integer $r\ge1$,
       \[
        \gen(\sphere^{r-1})=r.
       \]

 \item Let $X,Y$ be real Banach spaces, and let
       $\mathcal A\in\Sigma(X)$ and
       $\mathcal B\in\Sigma(Y)$.
       If $\varphi:\mathcal A\to\mathcal B$
       is an odd homeomorphism, then
       \[
        \gen(\mathcal A)=\gen(\mathcal B).
       \]
\end{enumerate}
\end{proposition}

The $k$-th variational eigenvalue is defined by the genus min--max principle
\begin{equation}\label{eq:genus-eigen}
 \lambda^D_{k,p}(\Omega):=
 \inf_{\substack{\mathcal A\subset\sphere_{p,\Omega}\ \mathrm{compact},\ \mathcal A=-\mathcal A\\\gen(\mathcal A)\ge k}}
 \ \sup_{u\in \mathcal A}\mathcal{E}_p^\Omega(u),
 \qquad 1\le k\le |\Omega|.
\end{equation}
This is the standard genus construction for variational graph $p$-eigenvalues; see \cite[Definition~2.1 and (3)]{TudiscoHein} and \cite[Section~3.2.1]{DeiddaTudiscoZhang}. When $p=2$, it agrees with the ordered spectrum, counted with multiplicity.

Define the $k$-way Dirichlet spectral partition value by
\begin{equation}\label{eq:Lkp}
 \mathcal L^D_{k,p}(\Omega):=\min_{\substack{A_1,\ldots,A_k\subset\Omega\\A_i\ne\emptyset,\ A_i\cap A_\ell=\emptyset\ (1\le i<\ell\le k)}}
 \max_{1\le i\le k}\lambda^D_{1,p}(A_i).
\end{equation}
The sets in \eqref{eq:Lkp} need not cover $\Omega$. The minimum is attained because $\Omega$ is finite. For $p=2$, this is the quantity denoted by $\widetilde\Gamma_k$ in \cite{HuaMunchWang}.
See also \cite[Section~9.1]{DeiddaTudiscoZhang} for graph spectral partitioning and \cite[Section~5]{BobkovParini} for the continuum $p$-Laplacian. 

\begin{lemma}\label{lem:easy-upper}
For $1\le k\le|\Omega|$,
\begin{equation}\label{eq:easy-upper}
 \lambda^D_{k,p}(\Omega)\le 2^{p-1}\mathcal L^D_{k,p}(\Omega).
\end{equation}
\end{lemma}

\begin{proof}
Let $A_1,\ldots,A_k$ be pairwise disjoint nonempty subsets of $\Omega$. For each $i$, choose a first Dirichlet eigenfunction $\phi_i$ on $A_i$ with $\|\phi_i\|_{p,\Omega}=1$. 
For $a=(a_1,\ldots,a_k)\in\mathbb R^k$, disjointness of the supports gives
\[
 \left\|\sum_{i=1}^k a_i\phi_i\right\|_{p,\Omega}^p
 =\sum_{i=1}^k|a_i|^p\|\phi_i\|_{p,\Omega}^p
 =\sum_{i=1}^k|a_i|^p.
\]
The map $(a_1,\ldots,a_k)\mapsto\sum_i a_i\phi_i$ is a linear isometry onto its range. Set
\[
 \mathcal S:=\left\{\sum_{i=1}^k a_i\phi_i:
 \sum_{i=1}^k|a_i|^p=1\right\}.
\]
Its restriction to the unit sphere of $\ell^p_k$ is an odd homeomorphism onto $\mathcal S$. In particular, $\mathcal S$ is compact and $-\mathcal S=\mathcal S$. Proposition~\ref{prop:genus-properties} gives $\gen(\mathcal S)=k$.

Fix $u=\sum_i a_i\phi_i\in\mathcal S$. Then $\sum_i|a_i|^p=1$. On a given edge $\{x,y\}$, at most two of the differences $\phi_i(x)-\phi_i(y)$ can be nonzero, since the supports are disjoint. Applying $|s+t|^p\le2^{p-1}(|s|^p+|t|^p)$ to $\sum_i a_i(\phi_i(x)-\phi_i(y))$ gives
\[
 \left|\sum_{i=1}^k a_i(\phi_i(x)-\phi_i(y))\right|^p
 \le 2^{p-1}\sum_{i=1}^k|a_i|^p|\phi_i(x)-\phi_i(y)|^p.
\]
Multiplying by $w_{xy}$ and summing over edges,
\[
 \mathcal E_p^\Omega(u)
 \le 2^{p-1}\sum_{i=1}^k|a_i|^p\mathcal E_p^\Omega(\phi_i)
 \le 2^{p-1}\max_{1\le i\le k}\lambda^D_{1,p}(A_i),
\]
where the last inequality uses $\sum_i|a_i|^p=1$ and the eigenfunction property of $\phi_i$.

Since $\mathcal S$ is admissible in the definition of $\lambda^D_{k,p}(\Omega)$, the preceding bound yields
\[
 \lambda^D_{k,p}(\Omega)
 \le \sup_{u\in\mathcal S}\mathcal E_p^\Omega(u)
 \le 2^{p-1}\max_{1\le i\le k}\lambda^D_{1,p}(A_i).
\]
The family $A_1,\ldots,A_k$ was arbitrary. Minimizing the right-hand side over all such families proves \eqref{eq:easy-upper}.
\end{proof}

For disjoint subsets $P,Q\subset\overline{\Omega}$, following \cite{HuaMunchWang,HuaWang2026}, define the $p$-capacity
\begin{equation}\label{eq:capacity}
 \Cap_p^\Omega(P,Q):=\inf\left\{\mathcal E_p^\Omega(u):u|_P=1,\ u|_Q=0,\ u\in\R^{\overline{\Omega}}\right\}.
\end{equation}
Clearly, $\Cap_p^\Omega(P,Q)=0$ if $P=\emptyset$ or $Q=\emptyset$, and $\Cap_p^\Omega(P,Q)$ is nondecreasing in both $P$ and $Q$. For each admissible $u$, set
\[
 v(x):=\min\{1,\max\{0,u(x)\}\}.
\]
Then $v$ is admissible and $\mathcal E_p^\Omega(v)\le\mathcal E_p^\Omega(u)$. The admissible functions valued in $[0,1]$ form a nonempty compact set, so the infimum is attained. For a nonempty subset $A\subset\Omega$, set
\begin{equation}\label{eq:alpha-subset}
 \alpha^D_p(A):=
 \min_{\emptyset\ne P\subset A}
 \frac{\Cap_p^\Omega(P,\overline{\Omega}\setminus A)}{m(P)}.
\end{equation}
Thus $\alpha^D_p(A)$ is the Dirichlet $p$-isocapacitary constant of $A$ relative to $\Omega$. For $A=\Omega$, it is the constant in \cite{HuaWang2026}; for $p=2$, compare \cite{HuaMunchWang}. Define the multiway Dirichlet $p$-isocapacitary constant
\begin{equation}\label{eq:Gamma}
 \Gamma^D_{k,p}(\Omega):=
 \min_{\substack{A_1,\ldots,A_k\subset\Omega\\
                  A_i\ne\emptyset,\
                  A_i\cap A_\ell=\emptyset\ (1\le i<\ell\le k)}}
 \max_{1\le i\le k}\alpha^D_p(A_i).
\end{equation}
This extends the multiway $2$-isocapacitary constant in \cite[p.~7 and Section~6]{HuaMunchWang}.

\subsection{First-order isocapacitary estimates}

\begin{proposition}\label{prop:first-capacity}
For every nonempty $A\subset\Omega$,
\begin{equation}\label{eq:first-capacity}
 \frac{1}{2^pC_p}\alpha_p^D(A)
 \le \lambda^D_{1,p}(A)
 \le \alpha_p^D(A),
\end{equation}
where
\begin{equation}\label{eq:Cp}
 C_p
 :=p\log4+\left(2-2^{1/(1-p)}\right)^{1-p}.
\end{equation}
\end{proposition}

\begin{proof}
Let $\mathcal C(A)$ be the connected components of the subgraph induced by $A$.
For each $C\in\mathcal C(A)$, regard $C$ as a Dirichlet region in $G$. Its vertices and neighbors lie in $\overline\Omega$. Extension by zero beyond its vertex boundary preserves the Dirichlet energy.
For $P\subset C$, the corresponding capacity is $\Cap_p^\Omega(P,\overline\Omega\setminus C)$.
Thus \cite[Theorem~1.2]{HuaWang2026} gives
\[
 \frac{1}{2^pC_p}\alpha_p^D(C)
 \le \lambda^D_{1,p}(C)
 \le \alpha_p^D(C).
\]
Therefore, it suffices to prove
\[
 \begin{aligned}
 \lambda^D_{1,p}(A)
 &=\min_{C\in\mathcal C(A)}\lambda^D_{1,p}(C),\\
 \alpha_p^D(A)
 &=\min_{C\in\mathcal C(A)}\alpha_p^D(C).
 \end{aligned}
\]

For the first identity, let $u$ be a nonzero function supported in $A$, and set $u_C:=u\mathbf1_C$ for $C\in\mathcal C(A)$. These functions have disjoint supports,
and no edge joins distinct components.
By \eqref{eq:first-subset},
\[
 \begin{aligned}
 \mathcal E_p^\Omega(u)
 =\sum_{C\in\mathcal C(A)}\mathcal E_p^\Omega(u_C)
 &\ge\sum_{C\in\mathcal C(A)}
       \lambda^D_{1,p}(C)\|u_C\|_{p,\Omega}^p\\
 &\ge
 \left(\min_{C\in\mathcal C(A)}\lambda^D_{1,p}(C)\right)
 \sum_{C\in\mathcal C(A)}\|u_C\|_{p,\Omega}^p\\
 &=
 \left(\min_{C\in\mathcal C(A)}\lambda^D_{1,p}(C)\right)
 \|u\|_{p,\Omega}^p.
 \end{aligned}
\]
By \eqref{eq:first-subset},
\[
 \lambda^D_{1,p}(A)
 \ge\min_{C\in\mathcal C(A)}\lambda^D_{1,p}(C).
\]
Conversely, testing functions supported in $C$ gives $\lambda^D_{1,p}(A)\le\lambda^D_{1,p}(C)$
for every $C\in\mathcal C(A)$. It follows that
\[
 \lambda^D_{1,p}(A)
 =\min_{C\in\mathcal C(A)}\lambda^D_{1,p}(C).
\]

For the second identity, fix a nonempty $P\subset A$. Take any $u:\overline\Omega\to\R$ with
\[
 u|_P=1,\qquad u|_{\overline\Omega\setminus A}=0.
\]
For $C\in \mathcal C(A)$, put $P_C:=P\cap C$ and $u_C:=u\mathbf1_C$. Each $u_C$ is admissible for $\Cap_p^\Omega(P_C, \overline\Omega\setminus C)$. Since no edge joins distinct components, 
\[
\begin{aligned}
\mathcal E_p^\Omega(u)
 &=\sum_{C\in\mathcal C(A)}\mathcal E_p^\Omega(u_C)\\
 &\geq \sum_{C\in\mathcal C(A)}\Cap_p^\Omega(P_C,\overline\Omega\setminus C)\\
 &\geq \sum_{C\in \mathcal C(A)}\alpha_p^D(C)m(P_C)\\
 &\geq \left(\min_{C\in\mathcal C(A)}\alpha_p^D(C)\right)m(P).     
\end{aligned}
\]

By \eqref{eq:alpha-subset},
\[
 \alpha_p^D(A)
 \ge\min_{C\in\mathcal C(A)}\alpha_p^D(C).
\] 

Conversely, fix $C\in\mathcal C(A)$ and a nonempty $P\subset C$.
Since $\overline\Omega\setminus A
\subset\overline\Omega\setminus C$,
capacity monotonicity gives
\[
 \alpha_p^D(A)
 \le
 \frac{\Cap_p^\Omega(P,\overline\Omega\setminus A)}{m(P)}
 \le
 \frac{\Cap_p^\Omega(P,\overline\Omega\setminus C)}{m(P)}.
\]
Minimizing over nonempty $P\subset C$ yields
$\alpha_p^D(A)\le\alpha_p^D(C)$.
Since $C$ is arbitrary, the preceding lower bound gives
\[
 \alpha_p^D(A)
 =\min_{C\in\mathcal C(A)}\alpha_p^D(C).
\]
Taking the minimum over the component comparisons
proves \eqref{eq:first-capacity}.
\end{proof}

We apply \eqref{eq:first-capacity} to each $A_i$ in an admissible family and take the maximum over $i$. Minimizing over all such families gives
\begin{equation}\label{eq:L-Gamma}
 \frac{1}{2^p C_p}\Gamma^D_{k,p}(\Omega)
 \le\mathcal L^D_{k,p}(\Omega)\le\Gamma^D_{k,p}(\Omega).
\end{equation}
For $1\le k\le|\Omega|$, define the $k$-way Dirichlet Cheeger constant by
\begin{equation}\label{eq:multiway-cheeger}
 h_k^D(\Omega):=
 \min_{\substack{
       P_1,\ldots,P_k\subset\Omega\\
       P_i\ne\emptyset,\;
       P_i\cap P_j=\emptyset\ (i\ne j)}}
 \max_{1\le i\le k}
 \frac{\displaystyle
       \sum_{\{x,y\}\in
       E(P_i,\overline\Omega\setminus P_i)}w_{xy}}
      {m(P_i)}.
\end{equation}
Set also
\[
 D_\Omega:= \max_{x\in\Omega}
 \frac{1}{m(x)} \sum_{y\in\overline\Omega}w_{xy}.
\]
For normalized vertex weights $m(x)=\sum_{y\in V}w_{xy}$, one has $D_\Omega=1$. 

We next compare the multiway Dirichlet $p$-isocapacitary constant with the Dirichlet Cheeger constant defined in \eqref{eq:multiway-cheeger}. For a nonempty set $P\subset\Omega$, write
\[
 b_\Omega(P):=
 \sum_{\{x,y\}\in E(P,\overline\Omega\setminus P)}
 w_{xy}.
\]
For normalized vertex weights, the combinatorial graph
distance on $G$ satisfies the intrinsic-metric condition
in \cite{KellerMugnolo}.
Its boundary measure on $G_\Omega$ is $b_\Omega(P)$,
since every edge has length one. The first-order Cheeger inequality \cite{KellerMugnolo} and \eqref{eq:first-capacity} give, for every nonempty $A\subset\Omega$,
\[
 a(p)D_\Omega^{1-p}\left(h_1^D(A)\right)^p
 \le \lambda^D_{1,p}(A)
 \le \alpha_p^D(A)
 \le h_1^D(A),
\]
where 
\[
h_1^D(A):=\min_{\emptyset\ne P\subset A} \frac{b_\Omega(P)}{m(P)}.
\]
The last inequality follows by testing $\Cap_p^\Omega(P,\overline\Omega\setminus A)$ with $\mathbf1_P$. For each admissible family $A_1,\ldots,A_k$, choose $P_i\subset A_i$ attaining $h_1^D(A_i)$. The sets $P_i$ are pairwise disjoint, so
\[
 h_k^D(\Omega)\le \max_i h_1^D(A_i).
\]
Conversely, taking $A_i=P_i$ and using $h_1^D(P_i)\le b_\Omega(P_i)/m(P_i)$ gives the reverse inequality after minimization. Hence
\[
 \min_{A_1,\ldots,A_k}\max_i h_1^D(A_i)
 =h_k^D(\Omega),
\]
where the minimum is over $k$ pairwise disjoint nonempty subsets of $\Omega$. Taking maxima and then minima in the local comparison, and recalling \eqref{eq:Gamma}, yields
\begin{equation}\label{eq:cheeger-capacity-comparison}
 a(p)D_\Omega^{1-p}
 \left(h_k^D(\Omega)\right)^p
 \le \Gamma^D_{k,p}(\Omega)
 \le h_k^D(\Omega),
\end{equation}
where $a(p)>0$ depends only on $p$.

\section{Partition tools and nonlinear reduction}
\label{sec:reduction}

\subsection{Orthogonal selection and the Mazur map}

We first record the orthogonal selection property of genus; see \cite[Proposition~5.3]{Struwe2008}.

\begin{lemma}\label{lem:orthogonal-selection}
Let $K$ be a compact symmetric subset of the unit sphere of a real Hilbert space. If $\gen(K)\ge d$, where $d\ge1$ is an integer, then $K$ contains $d$ mutually orthogonal vectors.
\end{lemma}

\begin{proof}
Since $\gen(K)\ge1$, the set $K$ is nonempty. Choose $h_1\in K$. Suppose that $h_1,\ldots,h_q\in K$ are orthonormal, where $1\le q<d$. Consider the continuous odd map
\[
 F_q:K\longrightarrow\mathbb R^q,
 \qquad
 F_q(h)=
 \left(\langle h,h_1\rangle,\ldots,\langle h,h_q\rangle\right).
\]
This map must have a zero. Otherwise, it would take values in $\mathbb R^q\setminus\{0\}$, and the definition of genus would yield $\gen(K)\le q<d$, contrary to the hypothesis. Choose $h_{q+1}\in K$ with $F_q(h_{q+1})=0$. Then
\[
 \langle h_{q+1},h_i\rangle=0
 \quad (1\le i\le q),
 \qquad
 \|h_{q+1}\|=1,
\]
where the last equality follows since $K$ lies in the unit sphere. Thus $h_1,\ldots,h_{q+1}$ are orthonormal, and induction completes the proof.
\end{proof}

For a finite set $W$ with weights $m(x)>0$, write
\[
 \|u\|_{p,W}^p:=\sum_{x\in W}m(x)|u(x)|^p,
 \qquad
 \sphere_{p,W}:=\{u:W\to\R:\|u\|_{p,W}=1\}.
\]
Define the Mazur map by
\begin{equation}\label{eq:Mazur}
 (M^W_{p,2}u)(x):=\sgn(u(x))|u(x)|^{p/2},
 \qquad x\in W.
\end{equation}
Its restriction to $\sphere_{p,W}$ is an odd homeomorphism onto the unit sphere of $\ell^2(W,m)$, with inverse $h\mapsto\sgn(h)|h|^{2/p}$; see \cite[Section~9.1]{BenyaminiLindenstrauss}. For $W=\Omega$, we write $M_{p,2}:=M^\Omega_{p,2}$ and extend its values by zero on $\delta\Omega$. In particular, $M_{p,2}$ preserves genus.

For coordinate vectors, write
\[
 \sphere_p^{d-1}:=\{a\in\R^d:\|a\|_p=1\}
\]
and define
\begin{equation}\label{eq:coordinate-Mazur}
 \mathfrak m^{(d)}_{p,2}(a)
 :=\left(\sgn(a_j)|a_j|^{p/2}\right)_{j=1}^d,
 \qquad a\in\R^d.
\end{equation}
The map $\mathfrak m^{(d)}_{p,2}$ is positively homogeneous of degree $p/2$, and its restriction to $\sphere_p^{d-1}$ is an odd homeomorphism onto $\sphere^{d-1}$.

\begin{lemma}\label{lem:Mazur}
Set $\gamma_p:=\min\{1,p/2\}$. There is a constant $L(p)\ge1$, independent of $W$, its weights, and $d$, such that
\begin{equation}\label{eq:Mazur-holder}
 \|M^W_{p,2}u-M^W_{p,2}v\|_{2,W}
 \le L(p)\|u-v\|_{p,W}^{\gamma_p}, 
 \qquad u,v\in\sphere_{p,W}.
\end{equation}
In particular,
\begin{equation}\label{eq:coordinate-Mazur-holder}
 \|\mathfrak m^{(d)}_{p,2}(a)
   -\mathfrak m^{(d)}_{p,2}(b)\|_2
 \le L(p)\|a-b\|_p^{\gamma_p},
 \qquad a,b\in\sphere_p^{d-1}.
\end{equation}
\end{lemma}

\begin{proof}
Put $\Phi_p(t):=\sgn(t)|t|^{p/2}$. If $1<p\le2$, then
\[
 |\Phi_p(t)-\Phi_p(s)|\le C(p)|t-s|^{p/2}.
\]
Squaring and summing with respect to $m$ gives
\[
 \|M^W_{p,2}u-M^W_{p,2}v\|_{2,W}^2
 \le C(p)\sum_{x\in W}m(x)|u(x)-v(x)|^p
 =C(p)\|u-v\|_{p,W}^p.
\]
If $p>2$, the mean value theorem gives
\[
 |\Phi_p(t)-\Phi_p(s)|
 \le C(p)(|t|+|s|)^{p/2-1}|t-s|.
\]
H\"older's inequality therefore yields
\begin{align*}
 \|M^W_{p,2}u-M^W_{p,2}v\|_{2,W}^2
 &\le C(p)\sum_{x\in W}m(x)
       (|u(x)|+|v(x)|)^{p-2}|u(x)-v(x)|^2\\
 &\le C(p)
 \left(
  \sum_{x\in W}m(x)(|u(x)|+|v(x)|)^p
 \right)^{(p-2)/p}
 \|u-v\|_{p,W}^2\\
 &\le C(p)(\|u\|_{p,W}+\|v\|_{p,W})^{p-2}
       \|u-v\|_{p,W}^2.
\end{align*}
Since $u$ and $v$ have unit norm, taking square roots proves \eqref{eq:Mazur-holder} in both cases. Taking $W=\{1,\ldots,d\}$ with counting measure gives
\eqref{eq:coordinate-Mazur-holder}.
\end{proof}

\subsection{Isotropic maps and separated pieces}

Early work on probabilistic metric partitions includes
Bartal \cite{Bartal1996}. For doubling metric spaces, padded decompositions were constructed by Gupta, Krauthgamer and Lee \cite{GuptaKrauthgamerLee2003}. We follow the terminology and notation of \cite[Section~5.2]{HuaHuangWang}.

\begin{definition}\label{def:random-partition}
Let $(X,g)$ be a finite nonempty metric space.
A \emph{partition} of $X$ is a map $P:X\to2^X$ for which
there are nonempty subsets $Q_1,\ldots,Q_N\subset X$ satisfying
\[
 Q_i\cap Q_j=\emptyset\quad(i\ne j),
 \qquad
 X=\bigcup_{i=1}^N Q_i,
\]
such that $P(\xi)=Q_i$ whenever $\xi\in Q_i$.
Thus $P(\xi)$ is the unique block containing $\xi$.
We denote by $\mathcal P(X)$ the collection of all partitions of $X$.

A \emph{random partition} of $X$ is a probability distribution
$\nu$ on $\mathcal P(X)$. Its support is
\[
 \supp\nu
 :=\{P\in\mathcal P(X):\nu(\{P\})>0\}.
\]
\end{definition}
We write $\mathbb P_\nu$ and $\mathbb E_\nu$ for probability
and expectation with respect to $\nu$.
 
For a metric space $(X,g)$, write
\[
 B_X(\xi,t):=\{\zeta\in X:g(\xi,\zeta)\le t\}.
\]
All balls are closed, and subsets carry the induced metric. In particular, if $X\subset Y$, then $B_X(\xi,t)=B_Y(\xi,t)\cap X$.

Let $d\ge1$ be an integer, let $W$ be finite, and let $z:W\to\sphere^{d-1}$ and $\rho:W\to(0,\infty)$ satisfy
\begin{equation}\label{eq:isotropy}
 \sum_{x\in W}\rho(x)z(x)z(x)^{\mathsf T}=I_d.
\end{equation}
Write $\rho(S):=\sum_{x\in S}\rho(x)$ for $S\subset W$. Since $\tr(z(x)z(x)^{\mathsf T})=1$, taking traces gives
\begin{equation}\label{eq:total-rho}
 \rho(W)=d.
\end{equation}

\begin{lemma}\label{lem:spreading}
Under \eqref{eq:isotropy}, if $0<r<1$ and a nonempty set $S\subset W$ satisfies $\diam_2 z(S):=\max\limits_{x,y\in S}\|z(x)-z(y)\|_2\le r$, then
\begin{equation}\label{eq:spreading}
 \rho(S)\le\left(1-\frac{r^2}{2}\right)^{-2}.
\end{equation}
\end{lemma}

\begin{proof}
Choose $u\in z(S)$. For every $x\in S$, we have 
\[                                               
\langle u,z(x)\rangle=1-\frac12\|u-z(x)\|_2^2   
 \geq 1-\frac{r^2}{2}>0.
\]  
By \eqref{eq:isotropy},  
\[
 1=\|u\|_2^2=u^{\mathsf T}I_d u= \sum_{x\in W}\rho(x)\langle u,z(x)\rangle^2
 \ge\sum_{x\in S}\rho(x)\langle u,z(x)\rangle^2
 \ge\left(1-\frac{r^2}{2}\right)^2\rho(S).
\]
Dividing by $\left(1-\frac{r^2}{2}\right)^2$ gives \eqref{eq:spreading}.
\end{proof}

We use random partitions to construct separated cores while retaining most of the mass.
To apply \cite[Theorem~5.8]{HuaHuangWang}, we first bound the doubling dimension of the ambient space.

Let $Y=(\mathbb R^d,\|\cdot\|)$, where $d\ge1$ and $\|\cdot\|$ is a norm. Denote by $\rho_Y$ the smallest integer $N$ such that every ball of radius $R>0$ can be covered by $N$ balls of radius $R/2$, and set $\dim_d(Y):=\log_2\rho_Y$. 

Fix $y\in Y$ and $R>0$. Choose a maximal $R/2$ separated set $\{y_1, \cdots, y_m\}$ in $B_Y(y,R)$. The ball of radius $R/2$ centered at these points cover $B_Y(y,R)$. Their open balls of radius $R/4$ are pairwise disjoint and lie in $B_Y(y, 5R/4)$. Comparison volume yields 
\[
\frac{(5R/4)^d}{(R/4)^d}=5^d.
\]
It follows that 
\[
\rho_Y\le5^d, \qquad \dim_d(Y)=\log_2\rho_Y\le d\log_2 5.
\]

Fix a finite nonempty $X\subset Y$, $r>0$ and $\delta\in(0,1)$. The cited theorem gives a random partition of $X$ with block diameters at most $r$ and padding parameter 
\[
\alpha=\frac{32\dim_d(Y)}{\delta}
\le\frac{32d\log_2 5}{\delta}.
\]
Its padding radius satisfies $r/\alpha\geq \delta r/(32d\log_2 5)$. We record the resulting statement below. 

\begin{theorem}\label{thm:padded-partition}
Let $Y$ be a real normed space of dimension $d\ge1$, and let $X\subset Y$ be finite and nonempty. Set
\[
 \Cpad:=32\log_2 5.
\]
For $r>0$ and $\delta\in(0,1)$, put
\[
\eta:=\frac{\delta r}{\Cpad d}.
\]
Then there exists a random partition $\mathcal P$ of $X$, with distribution $\nu$,  such that 
\begin{enumerate}
\item[(i)]
$\nu$-almost surely, every block $Q$ of $\mathcal P$ has diameter at most $r$.

\item[(ii)]
For every $\xi\in X$,
\begin{equation}\label{eq:padded-probability}
 \mathbb P_\nu\!\left[B_X(\xi,\eta)\subset\mathcal P(\xi)
 \right]\ge1-\delta,
\end{equation}
where $\mathcal P(\xi)$ denotes the block containing $\xi$.
\end{enumerate}
\end{theorem}

Taking expectations gives the following deterministic consequence.

\begin{corollary}\label{cor:partition-cores}
Let $Y,X,d,r,\delta,\eta$ be as in
Theorem~\ref{thm:padded-partition}, and let $\mu$ be a finite nonnegative measure on $X$. There is a partition
$\mathcal P$ of $X$ into subsets of diameter at most $r$  whose cores
\[
 Q^\circ:=\{\xi\in Q:B_X(\xi,\eta)\subset Q\},
 \qquad Q\in\mathcal P,
\]
satisfy
\begin{equation}\label{eq:retained-core-mass}
 \sum_{Q\in\mathcal P}\mu(Q^\circ)
 \ge(1-\delta)\mu(X).
\end{equation}
Distinct nonempty cores satisfy
\begin{equation}\label{eq:partition-core-separation}
 \dist_Y(Q^\circ,R^\circ)\ge\eta,
\end{equation}
where $\dist_Y$ is the distance induced by the norm of $Y$.
\end{corollary}

\begin{proof}
For each realization of $\mathcal P$, every $\xi\in X$ belongs to exactly one block, namely $\mathcal P(\xi)$, and $\xi\in\mathcal P(\xi)^\circ$ if and only if $B_X(\xi,\eta)\subset\mathcal P(\xi)$. Hence
\[
 \sum_{Q\in\mathcal P}\mu(Q^\circ)
 =\sum_{\xi\in X}\mu(\{\xi\})\,
   \mathbf 1_{\{B_X(\xi,\eta)\subset\mathcal P(\xi)\}}.
\]
Taking expectations with respect to $\nu$ and applying \eqref{eq:padded-probability} to each $\xi\in X$ gives
\begin{align*}
 \mathbb E_\nu\!\left[\sum_{Q\in\mathcal P}\mu(Q^\circ)\right]
 &=\sum_{\xi\in X}\mu(\{\xi\})\,
   \mathbb P_\nu\!\left[B_X(\xi,\eta)\subset\mathcal P(\xi)\right]\\
 &\ge\sum_{\xi\in X}\mu(\{\xi\})\,(1-\delta)
 =(1-\delta)\,\mu(X).
\end{align*}
Since $X$ is finite, there are only finitely many partitions of $X$; since $\nu$ is a probability measure supported on this finite set, some partition $\mathcal P_0\in\supp\nu$ satisfies
\[
\sum_{Q\in\mathcal P_0}\mu(Q^\circ)
\ge\mathbb E_\nu\!\left[\sum_{Q\in\mathcal P}\mu(Q^\circ)\right]\ge(1-\delta)\,\mu(X).
\]
By Theorem~\ref{thm:padded-partition}(i), every block of $\mathcal P_0$ has diameter at most $r$, so $\mathcal P_0$ satisfies \eqref{eq:retained-core-mass}.

For the separation of distinct cores, let $Q,R\in\mathcal P_0$ be distinct blocks with $Q^\circ,R^\circ\ne\emptyset$, and take $\xi\in Q^\circ$, $\zeta\in R^\circ$. The definition of $Q^\circ$ gives $B_X(\xi,\eta)\subset Q$. Since $Q$ and $R$ are distinct blocks of a partition, they are disjoint, whence $\zeta\notin Q$. Therefore $\zeta\notin B_X(\xi,\eta)$, that is,
$\|\xi-\zeta\|_Y>\eta$. As $\xi\in Q^\circ$ and
$\zeta\in R^\circ$ were arbitrary, we obtain
\[
 \dist_Y(Q^\circ,R^\circ)\ge\eta,
\]
which proves \eqref{eq:partition-core-separation}.
\end{proof}

We apply these results to directions in $\ell_p^d$. Let $W$ be a finite set with weights $m(x)>0$, and let $U:W\to \R^d$. Set
\[
 W_+:=\{x\in W:U(x)\ne0\},
 \qquad
 \rho(x):=m(x)\|U(x)\|_p^p.
\]
Define $s:W_+\to \sphere_p^{d-1}$ and $z:W_+\to \sphere_2^{d-1}$ by  
\begin{equation}\label{eq:directional-maps}
 s(x):=\frac{U(x)}{\|U(x)\|_p},
 \qquad
 z(x):=\mathfrak m^{(d)}_{p,2}(s(x)).
\end{equation}
Assume the isotropy relation
\begin{equation}\label{eq:isotropy-k}
 \sum_{x\in W_+}\rho(x)z(x)z(x)^{\mathsf T}=I_d.
\end{equation}
Let $X=s(W_+)$ and the pushforward measure $\rho_s$ on $X$ by
\begin{equation}\label{eq:directional-pushforward}
 \rho_s(A):=\rho(s^{-1}(A))
 =\sum_{\substack{x\in W_+\\s(x)\in A}}\rho(x),
 \qquad A\subset X.
\end{equation}
Since $\|z(x)\|_2=1$, taking traces in \eqref{eq:isotropy-k} gives $\rho_s(X)=\rho(W_+)=d$.

\begin{lemma}\label{lem:p-directional-separation}
Let $1<p<\infty$, and let $k\ge1$ be an integer.
With the notation above, assume \eqref{eq:isotropy-k}.
There is a constant $c(p)>0$, depending only on $p$,
such that the following assertions hold.
\begin{enumerate}
\item[(i)]
If $d=k$, there are pairwise disjoint sets
$T_1,\ldots,T_k\subset W_+$ satisfying
\[
 \rho(T_i)\ge\frac12
 \quad(1\le i\le k),
 \qquad
 \dist_p(s(T_i),s(T_j))
 \ge c(p)k^{-2-\frac1{2\gamma_p}}
 \quad(i\ne j).
\]

\item[(ii)]
If $k\ge2$ and $d=\lfloor3k/2\rfloor$, there are an integer $N\ge k$
and pairwise disjoint sets $T_1,\ldots,T_N\subset W_+$ satisfying
\[
 N-k+1\ge\frac{k}{4},
 \qquad
 \rho(T_i)\ge\frac12
 \quad(1\le i\le N),
\]
and
\[
 \dist_p(s(T_i),s(T_j))\ge c(p)k^{-1}
 \quad(i\ne j).
\]
Here $\gamma_p=\min\{1,p/2\}$.
\end{enumerate}
\end{lemma}

\begin{proof}
Recall that $X=s(W_+)$ and
$\rho_s(A)=\rho(s^{-1}(A))$ for $A\subset X$.
Taking traces in \eqref{eq:isotropy-k} and using
$\|z(x)\|_2=1$, we obtain
\[
 \rho_s(X)
 =\sum_{x\in W_+}\rho(x)\|z(x)\|_2^2
 =\operatorname{tr}(I_d)
 =d.
\]

Let $r>0$ satisfy $L(p)r^{\gamma_p}<1$.
For every nonempty $A\subset X$ with $\diam_p A\le r$,
\eqref{eq:coordinate-Mazur-holder} gives
\[
 \diam_2 z(s^{-1}(A))
 \le L(p)(\diam_p A)^{\gamma_p}
 \le L(p)r^{\gamma_p}.
\]
Lemma~\ref{lem:spreading} gives
\begin{equation}\label{eq:directional-small-mass}
 \rho_s(A)
 \leq  \left(1-\frac{L(p)^2r^{2\gamma_p}}2\right)^{-2}.
\end{equation}
For $0<\delta<1$, apply Corollary~\ref{cor:partition-cores} to $\mu=\rho_s$ in $(\R^d,\|\cdot\|_p)$ at scale $r$. We obtain nonempty cores $K_1,\ldots,K_m$ satisfy
\[
 \sum_{\ell=1}^m\rho_s(K_\ell)\ge(1-\delta)d,
 \qquad
 \diam_p K_\ell\le r,
 \qquad
 \dist_p(K_\ell,K_q)
 \ge\frac{\delta r}{\Cpad d}
 \quad(\ell\ne q).
\]
We choose the parameters and group the cores
separately in the two cases.

\medskip
\noindent
\emph{(i) $d=k$.}
Set
\[
 r_k:=(3L(p)\sqrt{k})^{-1/\gamma_p},
 \qquad
 \delta:=\frac1{4k},
 \qquad
 \eta_k:=\frac{r_k}{4\Cpad k^2}.
\]
The cores have total mass at least $k-\frac{1}{4}$ and their pairwise distance are at least  $\eta_k$. By \eqref{eq:directional-small-mass},
\begin{equation}\label{eq:core-mass-bound}
\begin{aligned}
 \rho_s(K_\ell)
 &\le\left(1-\frac1{18k}\right)^{-2}\\
 &\le\left(1-\frac1{9k}\right)^{-1}
 =1+\frac1{9k-1}
 \le1+\frac1{8k}=:M_k,
\end{aligned}
\end{equation}
the second inequality follows from $(1-t)^2\ge1-2t$.

To keep each group's mass at most $M_k$, place the cores of mass at least $1/2$ first and let each form a group by itself. We first construct $G_1$. If $\rho_s(K_1)\ge1/2$, set
\[
 G_1:=K_1.
\]
If $\rho_s(K_1)<1/2$, add $K_2,K_3,\ldots$ successively until the accumulated mass first reaches or exceeds $1/2$. More precisely, let $\ell_1\ge2$ be the smallest index such that
\[
 \sum_{\ell=1}^{\ell_1-1}\rho_s(K_\ell)<\frac12\leq \sum_{\ell=1}^{\ell_1}\rho_s(K_\ell)
\]
and set
\[
 G_1:=\bigcup_{\ell=1}^{\ell_1}K_\ell.
\]
Such an index exists since the total core mass is at least $k-1/4>1/2$. Repeat this construction with the unused cores, without changing their original order, as long as their total mass at least $1/2$.

Let $G_1,\ldots,G_N$ be the resulting groups, and let $R$ be the union of the unused cores. The stopping rule gives
\[
 \rho_s(R)<\frac12.
\]
By our ordering, each core of mass at least $1/2$ forms a group by itself, with mass in $[1/2,M_k]$. Every other group consists of cores of mass less than $1/2$. Its mass before the last addition is less than $1/2$, so its final mass lies in $[1/2,1)$. Since $M_k>1$, we obtain
\[
 \frac12\le\rho_s(G_i)\le M_k,
 \qquad 1\le i\le N.
\]
If $N\le k-1$, then
\begin{align*}
 k-\frac14
 &\le\sum_{\ell=1}^m\rho_s(K_\ell)
 =\sum_{i=1}^N\rho_s(G_i)+\rho_s(R)\\
 &<(k-1)M_k+\frac12\\
 &=k-\frac38-\frac1{8k}
 <k-\frac14,
\end{align*}
a contradiction.
Thus $N\ge k$, and we retain $G_1,\ldots,G_k$.

\medskip
\noindent
\emph{(ii) $k\ge2$ and $d=\lfloor3k/2\rfloor$.}
Set
\[
 r_p:=(\sqrt{32}L(p))^{-1/\gamma_p},
 \qquad
 \delta:=\frac1{16},
 \qquad
 \eta:=\frac{r_p}{24\Cpad k}.
\]
The total cores mass at least $15d/16$. Since $d\leq \frac{3k}{2}$, the cores satisfy 
\[
 \dist_p(K_\ell,K_q)
 \ge\frac{r_p}{16\Cpad d}
 \ge\eta
 \qquad(\ell\ne q),
\]
since $d\le3k/2$. By \eqref{eq:directional-small-mass},
\begin{equation}\label{eq:oversampled-core-mass}
 \rho_s(K_\ell)
 \le\left(1-\frac1{64}\right)^{-2}
 \le\left(1-\frac1{32}\right)^{-1}
 =\frac{32}{31}<\frac{17}{16}.
\end{equation}

Group the cores as in case~\textup{(i)}, keeping each core of mass at least $1/2$ in a separate group and combining only the smaller cores. Denote the resulting groups by $G_1,\ldots,G_N$ and let $R$ be the union of the unused cores. A group formed from smaller cores has mass less than $1$. Thus
\begin{equation}\label{eq:group-mass}
 \frac12\le\rho_s(G_i)\le\frac{17}{16}
 \quad(1\le i\le N),  \qquad \rho_s(R)<\frac12.
\end{equation}
It follows that
\[
 \frac{15d}{16}
 \le\sum_{\ell=1}^m\rho_s(K_\ell)
 =\sum_{i=1}^N\rho_s(G_i)+\rho_s(R)
 <\frac{17N}{16}+\frac12.
\]
Using $d\ge(3k-1)/2$, we obtain
\[
 N-k+1
 >\frac{15d-17k+9}{17}
 \ge\frac{11k+3}{34}
 >\frac{k}{4}.
\]
Hence $N\ge k$. In this case, we retain all $N$ groups.
 
Each core is a union of cores, and no cores is used twice. The separation of the cores therefore gives
\[
 \dist_p(G_i,G_j)\ge
 \begin{cases}
  \eta_k,&d=k,\\
  \eta,&k\ge2,\ d=\lfloor3k/2\rfloor,
 \end{cases}
 \qquad i\ne j.
\]
In particular, the retained groups are pairwise disjoint. For each retained group, set $T_i:=s^{-1}(G_i)$. These sets are pairwise disjoint. By the definition of $\rho_s$ and $G_i\subset X=s(W_+),$
\[
 \rho(T_i)=\rho_s(G_i).
\]
Since $G_i\subset X=s(W_+)$, we also have
$s(T_i)=G_i$.
Hence $\rho(T_i)\ge1/2$, and for $i\ne j$,
\[
 \dist_p(s(T_i),s(T_j))
 \ge
 \begin{cases}
  \displaystyle
  \eta_k
  =\frac{(3L(p))^{-1/\gamma_p}}{4\Cpad}
   k^{-2-\frac1{2\gamma_p}},
  &\text{in case (i)},\\[6pt]
  \displaystyle
  \eta
  =\frac{(\sqrt{32}L(p))^{-1/\gamma_p}}
         {24\Cpad}\,k^{-1},
  &\text{in case (ii)}.
 \end{cases}
\]
Thus both assertions hold with
\[
 c(p):=
 \min\left\{
  \frac{(3L(p))^{-1/\gamma_p}}{4\Cpad},
  \frac{(\sqrt{32}L(p))^{-1/\gamma_p}}{24\Cpad}
 \right\}>0.
\]
\end{proof}

\subsection{Radial localization}

The separated directions will be localized by homogeneous extensions of Lipschitz cutoffs.

\begin{lemma}\label{lem:radial}
Let $(Y,\|\cdot\|)$ be a normed space, and let
$\theta$ be an $L$-Lipschitz function on its unit sphere,
taking values in $[0,1]$. Define
\[
 \mathcal R_\theta(v):=
 \begin{cases}
  \|v\|\theta(\frac{v}{\|v\|}),&v\ne0,\\
  0,&v=0.
 \end{cases}
\]
Then
\begin{equation}\label{eq:radial}
 |\mathcal R_\theta(v)-\mathcal R_\theta(w)|
 \le(1+2L)\|v-w\|
 \qquad(v,w\in Y).
\end{equation}

In particular, let $Y=(\R^d,\|\cdot\|_p)$,
where $1<p<\infty$ and $d\ge1$ is an integer.
For a nonempty set $T\subset\sphere_p^{d-1}$
and $0<\eta\le1$, define
\[
 \theta(\xi):=
 \left(1-\eta^{-1}\dist_p(\xi,T)\right)_+,
 \qquad \xi\in\sphere_p^{d-1}.
\]
Then
\begin{equation}\label{eq:radial-cutoff-p}
 |\mathcal R_\theta(v)-\mathcal R_\theta(w)|
 \le3\eta^{-1}\|v-w\|_p
 \qquad(v,w\in\R^d).
\end{equation}
\end{lemma}

\begin{proof}
If $v=0$ or $w=0$, \eqref{eq:radial} follows from $0\le\theta\le1$.
Otherwise, by symmetry, write $v=as$ and $w=bt$, where $s,t$ are unit vectors and $a\ge b>0$.
Then
\begin{align*}
 |\mathcal R_\theta(v)-\mathcal R_\theta(w)|
 &=\bigl|(a-b)\theta(s)
       +b\left(\theta(s)-\theta(t)\right)\bigr|\\
 &\le(a-b)+bL\|s-t\|.
\end{align*}
The reverse triangle inequality gives
\[
 a-b\le\|v-w\|.
\]
Also, $b(s-t)=(v-w)-(a-b)s$, so
\[
 b\|s-t\| \le\|v-w\|+(a-b) \le2\|v-w\|.
\]
Using these bounds and the assumption on $\theta$, we obtain
\[
 |\mathcal R_\theta(v)-\mathcal R_\theta(w)|
 \le(1+2L)\|v-w\|,
\]
which proves \eqref{eq:radial}.

The specified cutoff take values in $[0,1]$ and is $\theta^{-1}$-Lipschitz, since the distance to $T$ and the positive-part map are $1$-Lipschitz. Applying \eqref{eq:radial} and using $\eta\le1$ gives
\[
 |\mathcal R_\theta(v)-\mathcal R_\theta(w)|
 \le(1+2\eta^{-1})\|v-w\|_p
 \le3\eta^{-1}\|v-w\|_p.
\]
This proves \eqref{eq:radial-cutoff-p}.
\end{proof}

For $W\subset\overline\Omega$ and $g:\overline\Omega\to\R$, write
\[
 \|g\|_{p,W}^p:=\sum_{x\in W}m(x)|g(x)|^p.
\]
All supports below are taken in $\overline\Omega$. In the next proposition, mass is measured on $W$ and orthogonality is imposed there, where energy is computed on $G_\Omega$. The localized functions have pairwise disjoint supports. We apply the proposition with $W=\Omega$ for the Dirichlet problem and $W=\delta\Omega$ for the Steklov problem.

\begin{proposition}\label{prop:localization}
Let $1<p<\infty$ and let $k\ge1$ be an integer. Fix $d\in\{k,\lfloor3k/2\rfloor\}$, and a nonempty set $W\subset\overline\Omega$, and functions $F_1,\ldots,F_d:\overline\Omega\to\R$.
Suppose that
\[
 h_\ell(x):=\sgn(F_\ell(x))|F_\ell(x)|^{p/2},
 \qquad x\in W,\quad 1\le\ell\le d,
\]
form an orthonormal family in $\ell^2(W,m)$ and that
\[
 \sum_{\ell=1}^d\mathcal E_p^\Omega(F_\ell)
 \le d\Lambda
\]
for some $\Lambda\ge0$.

There is a constant $C(p)>0$, depending only on $p$, such that one can find functions
$g_1,\ldots,g_k:\overline\Omega\to[0,\infty)$ with pairwise disjoint supports satisfying
\[
 \|g_i\|_{p,W}=1,
 \qquad
 \supp g_i\subset
 \bigcup_{\ell=1}^d\supp F_\ell,
 \qquad 1\le i\le k,
\]
and
\begin{equation}\label{eq:localization}
 \max_{1\le i\le k}\mathcal E_p^\Omega(g_i)
 \le C(p)\Lambda
 \begin{cases}
  k^{\beta_p}, & d=k,\\
  k^p,        & k\ge2,\ d=\lfloor3k/2\rfloor.
 \end{cases}
\end{equation}
Here $\beta_p$ is defined in \eqref{eq:beta}.
\end{proposition}

\begin{proof}
Set
\[
 U(x):=(F_1(x),\ldots,F_d(x)),
 \qquad x\in\overline\Omega,
\]
and
\[
 H(x):=(h_1(x),\ldots,h_d(x)),
 \qquad x\in W.
\]
Let
\[
 W_+:=\{x\in W:U(x)\ne0\},
 \qquad
 \rho(x):=m(x)\|U(x)\|_p^p
 \quad(x\in W_+).
\]
For $x\in W_+$, define
\[
 s(x):=\frac{U(x)}{\|U(x)\|_p},
 \qquad
 z(x):=\frac{H(x)}{\|H(x)\|_2}.
\]
The definition of $h_\ell$ gives
\[
 \|H(x)\|_2^2=\|U(x)\|_p^p,
 \qquad
 z(x)=\mathfrak m^{(d)}_{p,2}(s(x)).
\]
Since $H=0$ on $W\setminus W_+$, orthonormality yields
\[
 \sum_{x\in W_+}\rho(x)z(x)z(x)^{\mathsf T}
 = \sum_{x\in W}m(x)H(x)H(x)^{\mathsf T}
 =I_d.
\]

Suppose first that $d=k$. Lemma~\ref{lem:p-directional-separation} gives
pairwise disjoint sets $T_1,\ldots,T_k\subset W_+$ such that
\[
 \rho(T_i)\ge\frac12,
 \qquad
 \dist_p(s(T_i),s(T_j))
 \ge c(p)k^{-2-\frac1{2\gamma_p}}
 \quad(i\ne j),
\]
where $\gamma_p=\min\{1,p/2\}$. Decrease $c(p)$, if necessary, so that $c(p)\le1$,
and set
\[
 \eta:=\frac{c(p)}3
 k^{-2-\frac1{2\gamma_p}}.
\]
Then $0<\eta\le1$, and the sets $s(T_i)$ are $3\eta$-separated.

For $1\le i\le k$, define
\begin{equation}\label{eq:localization-cutoffs}
 \begin{aligned}
 \theta_i(\xi)
 &:= \left(1-\eta^{-1}\dist_p(\xi,s(T_i))\right)_+,
 \qquad \xi\in\sphere_p^{d-1},\\
 \widetilde g_i
 &:=\mathcal R_{\theta_i}\circ U.
 \end{aligned}
\end{equation}
These functions are nonnegative and vanish wherever $U=0$. Hence
\[
 \supp\widetilde g_i
 \subset\bigcup_{\ell=1}^d\supp F_\ell.
\]
Their supports are pairwise disjoint in $\overline\Omega$. Indeed, if $\widetilde g_i(x)>0$ and
$\widetilde g_j(x)>0$ for $i\ne j$, then $U(x)\ne0$, and the direction $\xi:=U(x)/\|U(x)\|_p$ satisfies
\[
 \dist_p(\xi,s(T_i))<\eta,
 \qquad
 \dist_p(\xi,s(T_j))<\eta.
\]
The triangle inequality would give $3\eta\leq \dist_p(s(T_i),s(T_j))<2\eta$, a contradiction. 

On $T_i$, the cutoff equals one, so $\widetilde g_i(x)=\|U(x)\|_p$. Hence,
\[
\|\widetilde g_i\|_{p,W}^p \ge\sum_{x\in T_i}m(x)\|U(x)\|_p^p=\rho(T_i)\ge\frac12.
\]
For each edge $\{x,y\}$ of $G_\Omega$. \eqref{eq:radial-cutoff-p} gives
\[
|\widetilde g_i(x)-\widetilde g_i(y)|\le3\eta^{-1}\|U(x)-U(y)\|_p
\]
Summing the $p$-th powers with weight $w_{xy}$, we obtain
\begin{align*}
 \mathcal E_p^\Omega(\widetilde g_i)
 &\le3^p\eta^{-p} \sum_{\{x,y\}\in E(\Omega,\overline\Omega)}
 w_{xy}\|U(x)-U(y)\|_p^p\\
 &=3^p\eta^{-p} \sum_{\ell=1}^k\mathcal E_p^\Omega(F_\ell)\\
 &\le3^p\eta^{-p}k\Lambda.
\end{align*}

Consequently,
\[
 \frac{\mathcal E_p^\Omega(\widetilde g_i)}
      {\|\widetilde g_i\|_{p,W}^p}
 \le2\cdot3^p\eta^{-p}k\Lambda
 \le C(p)k^{\beta_p}\Lambda,
\]
where we used
\[
 1+2p+\frac{p}{2\gamma_p}
 =
 \begin{cases}
 2+2p, & 1<p\le 2,\\[1mm]
 1+\dfrac{5p}{2}, & 2\le p<\infty,
 \end{cases}
 =\beta_p,
\]
since $\gamma_p=\min\{1,p/2\}$. This gives the required Rayleigh quotient bound when $d=k$.

Now suppose that $k\ge2$ and $d=\lfloor3k/2\rfloor$.
Let $T_1, \ldots, T_N\subset W_+$ be pairwise disjoint sets given by Lemma~\ref{lem:p-directional-separation}\textup{(ii)}. Then $N\geq k$ and
\[
 N-k+1\ge\frac{k}{4},
 \qquad \rho(T_i)\ge\frac12,
 \qquad
 \dist_p(s(T_i),s(T_j))\ge c(p)k^{-1}
 \quad(i\ne j).
\]
Decrease $c(p)$ if necessary so that $c(p)\le1$, and set
\[
 \eta:=\frac{c(p)}{3k}\in(0,1].
\]
For $1\leq i\leq N$, define $\eta_i$ and $\widetilde g_i$ by \eqref{eq:localization-cutoffs}.
These functions are nonnegative and vanish wherever $U=0$. Their supports are pairwise disjoint by the argument used in the first case. Since the cutoff equals one on $T_i$,     
\[
\|\widetilde g_i\|_{p,W}^p  \ge\sum_{x\in T_i}m(x)\|U(x)\|_p^p=\rho(T_i)\ge\frac12.
\]

On each edge $\{x,y\}$, at most two differences $\widetilde g_i(x)-\widetilde g_i(y)$ are nonzero. Since at most one function is nonzero at each endpoint. By \eqref{eq:radial-cutoff-p}, 
\[
\sum_{i=1}^N|\widetilde g_i(x)-\widetilde g_i(y)|^p\le2\cdot3^p\eta^{-p}\|U(x)-U(y)\|_p^p.
\]
Summing over the edges and using $\eta=c(p)/(3k)$ and $d\le3k/2$, we obtain
\begin{align*}
 \sum_{i=1}^N\mathcal E_p^\Omega(\widetilde g_i)
 &\le2\cdot3^p\eta^{-p}
       \sum_{\ell=1}^d\mathcal E_p^\Omega(F_\ell)\\
 &\le2\cdot3^p\eta^{-p}d\Lambda
 \le C(p)k^{p+1}\Lambda.
\end{align*}

Set
\[
R_i:=\frac{\mathcal E_p^\Omega(\widetilde g_i)}{\|\widetilde g_i\|_{p,W}^p},
\]
and order the functions so that $R_1\le\cdots\le R_N$. The mass lower bound and this ordering give
\[
(N-k+1)R_k \leq\sum_{i=k}^N R_i \leq\sum_{i=1}^N R_i \leq 2\sum_{i=1}^N\mathcal E_p^\Omega(\widetilde g_i)\leq C(p)k^{p+1}\Lambda.
\]
Since $N-k+1\ge k/4$, we obtain
\[
 \max_{1\le i\le k}R_i=R_k\le C(p)k^p\Lambda.
\]
Retain $\widetilde g_1,\ldots,\widetilde g_k$.

In both cases, the selected functions have positive $W$-norms. Normalized them by setting
\[
g_i:=\frac{\widetilde g_i}{\|\widetilde g_i\|_{p,W}},\qquad 1\le i\le k.
\]
Then
\[
\|g_i\|_{p,W}=1, \qquad \mathcal E_p^\Omega(g_i)=\frac{\mathcal E_p^\Omega(\widetilde g_i)}
{\|\widetilde g_i\|_{p,W}^p}.
\]
The Rayleigh quotient bounds above give \eqref{eq:localization}. Positive rescaling preserves nonnegativity and leaves the supports unchanged.
\end{proof}

\section{Proofs of the Dirichlet estimates}
\label{sec:reduction-proof}

\begin{proof}[Proof of Theorem~\ref{thm:intro-main}]
Lemma~\ref{lem:easy-upper} and \eqref{eq:L-Gamma} give
\[
 \lambda^D_{k,p}(\Omega)
 \le2^{p-1}\mathcal L^D_{k,p}(\Omega)
 \le2^{p-1}\Gamma^D_{k,p}(\Omega).
\]

For the lower bound, fix $\varepsilon>0$ and use \eqref{eq:genus-eigen} to choose a compact symmetric family $\mathcal A\subset\sphere_{p,\Omega}$ satisfying 
\begin{equation}\label{eq:A-low}
\gen(\mathcal A)\ge k, \qquad \sup_{f\in\mathcal A}\mathcal E_p^\Omega(f)\le\lambda^D_{k,p}(\Omega)+\varepsilon.
\end{equation}
The restriction of $M_{p,2}$ to $\mathcal A$ is an odd homeomorphism onto $M_{p,2}(\mathcal A)$. By Proposition~\ref{prop:genus-properties},
\[
\gen\left(M_{p,2}(\mathcal A)\right)=\gen(\mathcal A)\ge k.
\]
Lemma~\ref{lem:orthogonal-selection} therefore provides vectors $h_1,\ldots,h_k\in M_{p,2}(\mathcal A)$ that are orthonormal in $\ell^2(\Omega,m)$.

Set
\[
F_\ell:=M_{p,2}^{-1}h_\ell\in\mathcal A, \qquad 1\le\ell\le k.
\]
Since $\mathcal A\subset\sphere_{p,\Omega} \subset\R^{\overline\Omega}_0$, each $F_\ell$ vanishes on $\delta\Omega$. By the definition of the Mazur map,
\[
h_\ell(x)=\sgn(F_\ell(x))|F_\ell(x)|^{p/2}\qquad(x\in\Omega).
\]
Moreover, \eqref{eq:A-low} gives
\[
\sum_{\ell=1}^k\mathcal E_p^\Omega(F_\ell)\le k\left(\lambda^D_{k,p}(\Omega)+\varepsilon\right).
\]
We apply Proposition~\ref{prop:localization} with
\[
W=\Omega,\qquad d=k,\qquad \Lambda=\lambda^D_{k,p}(\Omega)+\varepsilon.
\]
This gives nonnegative functions $g_1,\ldots,g_k$ on $\overline\Omega$ with pairwise disjoint supports satisfying
\[
\|g_i\|_{p,\Omega}=1,\qquad 1\le i\le k,
\]
and
\[
\max_{1\le i\le k}\mathcal E_p^\Omega(g_i)\le C(p)k^{\beta_p}\left(\lambda^D_{k,p}(\Omega)+\varepsilon\right).
\]
The support conclusion gives
\[
\supp g_i\subset\bigcup_{\ell=1}^k\supp F_\ell.
\]
Thus $g_i(x)=0$ whenever all $F_\ell(x)$ vanish. Since each $F_\ell$ vanishes on $\delta\Omega$, so does $g_i$. Hence
\[
 \supp g_i\subset\Omega,
 \qquad 1\le i\le k.
\]

Let $A_i:=\supp g_i$. These are pairwise disjoint nonempty subsets of $\Omega$, so they form an admissible family in \eqref{eq:Gamma}. By Proposition \ref{prop:first-capacity} and the variational characterization of $\lambda^D_{1,p}(A_i)$,
\begin{align*}
\Gamma^D_{k,p}(\Omega)
&\le\max_{1\le i\le k}\alpha^D_p(A_i)
\le2^pC_p\max_{1\le i\le k}\lambda^D_{1,p}(A_i)\\
&\le2^pC_p\max_{1\le i\le k}\mathcal E_p^\Omega(g_i)
\le2^pC_pC(p)k^{\beta_p}\left(\lambda^D_{k,p}(\Omega)+\varepsilon\right).
\end{align*}
where the third inequality uses $\|g_i\|_{p,\Omega}=1$. Since $\varepsilon>0$ is arbitrary,  the lower bound follows with $c(p)=(2^pC_pC(p))^{-1}$. 
\end{proof}

\begin{proof}[Proof of Theorem~\ref{thm:intro-over}]
The case $k = 1$ follows from Theorem \ref{thm:intro-main}. For $k\geq 2$, set $d:=\lfloor3k/2\rfloor$ and fix $\varepsilon>0$. By \eqref{eq:genus-eigen}, choose a compact symmetric family $\mathcal A\subset\sphere_{p,\Omega}$ such that
\[
\gen(\mathcal A)\ge d, \qquad \sup_{f\in\mathcal A}\mathcal E_p^\Omega(f)\le\lambda^D_{d,p}(\Omega)+\varepsilon.
\]
Since the Mazur map is an odd homeomorphism, Proposition~\ref{prop:genus-properties} gives
\[
\gen\left(M_{p,2}(\mathcal A)\right)=\gen(\mathcal A)\ge d.
\]
By Lemma~\ref{lem:orthogonal-selection}, we can choose $h_1,\ldots,h_d\in M_{p,2}(\mathcal A)$ orthonormal in $\ell^2(\Omega,m)$. Set
\[
F_\ell:=M_{p,2}^{-1}h_\ell\in\mathcal A,\qquad 1\le\ell\le d.
\]
Each $F_\ell$ lies in $\mathcal A\subset\sphere_{p,\Omega}\subset\R^{\overline\Omega}_0$,
and hence vanishes on $\delta\Omega$. By the definition of Mazur map, 
\[
h_\ell(x)=\sgn(F_\ell(x))|F_\ell(x)|^{p/2}\qquad(x\in\Omega).
\]
The energy bound on $\mathcal A$ also gives
\[
\sum_{\ell=1}^d\mathcal E_p^\Omega(F_\ell)\le d\left(\lambda^D_{d,p}(\Omega)+\varepsilon\right).
\]
Apply Proposition~\ref{prop:localization} with
\[
W=\Omega,\qquad d=\lfloor3k/2\rfloor,\qquad \Lambda=\lambda^D_{d,p}(\Omega)+\varepsilon.
\]
We obtain nonnegative functions $g_1,\ldots,g_k$ on $\overline\Omega$ with pairwise disjoint supports. They satisfy
\[
\|g_i\|_{p,\Omega}=1,\qquad 1\le i\le k,
\]
and
\[
\max_{1\le i\le k}\mathcal E_p^\Omega(g_i)\le C_0(p)k^p\left(\lambda^D_{d,p}(\Omega)+\varepsilon\right).
\]
The support conclusion gives
\[
\supp g_i\subset\bigcup_{\ell=1}^d\supp F_\ell.
\]
Thus the sets $A_i:=\supp g_i$ are pairwise disjoint nonempty subsets of $\Omega$. By \eqref{eq:Gamma} and \eqref{eq:first-capacity},  
\begin{align*}
\Gamma^D_{k,p}(\Omega)
&\le\max_{1\le i\le k}\alpha^D_p(A_i)\\
&\le2^pC_p\max_{1\le i\le k}\lambda^D_{1,p}(A_i)\\
&\le2^pC_p\max_{1\le i\le k}\mathcal E_p^\Omega(g_i)\\
&\le2^pC_pC_0(p)k^p\left(\lambda^D_{d,p}(\Omega)+\varepsilon\right),
\end{align*}
The third inequality uses $g_i$ as a normalized test function for $\lambda^D_{1,p}(A_i)$.
Letting $\varepsilon\downarrow0$ proves \eqref{eq:intro-over} with $C(p)=2^pC_pC_0(p)$.
\end{proof}

\section{The \texorpdfstring{$p$}{p}-Steklov problem}\label{sec:steklov}
Throughout this section, assume that $\Omega$ is connected and that $|\delta\Omega|\ge2$. Then $G_\Omega$ is connected. The purpose of this section is to prove the Steklov estimates stated in Theorem~\ref{thm:intro-steklov}. We first recall the nonlinear Dirichlet-to-Neumann energy on $\delta\Omega$ and define its variational eigenvalues by the Krasnosel'skii genus. We then introduce the associated multiway Dirichlet--Steklov $p$-isocapacitary constants. A localized coarea inequality relates these constants to boundary Rayleigh quotients, while capacitary potentials yield the reverse
comparison.

For $u:\overline\Omega\to\R$, define its outward $p$-normal derivative by
\[
 \partial_{\nu,p}u(z)
 :=
 \frac{1}{m(z)}
 \sum_{\substack{x\in\Omega\\x\sim z}}
 w_{xz}|u(z)-u(x)|^{p-2}\left(u(z)-u(x)\right),
 \qquad z\in\delta\Omega.
\]
For $f:\delta\Omega\to\R$, define the boundary energy by
\begin{equation}\label{eq:steklov-energy}
 \mathcal S_p(f)
 :=
 \min\left\{
 \mathcal E_p^\Omega(u):
 u:\overline\Omega\to\R,\ 
 u|_{\delta\Omega}=f
 \right\}.
\end{equation}
For each $f\in\R^{\delta\Omega}$, the minimum defining $\mathcal S_p(f)$ is attained by a unique function. We denote it by $H_pf$, the $p$-harmonic extension of $f$.
Thus
\[
 (H_pf)|_{\delta\Omega}=f,
 \qquad
 \mathcal E_p^\Omega(H_pf)=\mathcal S_p(f).
\]

Set
\[
 \|f\|_{p,B}^p:=\sum_{z\in B}m(z)|f(z)|^p,
 \qquad
 \sphere_{p,B}:=\{f\in\R^B:\|f\|_{p,B}=1\}.
\]
By convexity and the minimizing property of $H_pf$, the functional $\mathcal S_p$ is continuously differentiable, with
\[
 D\mathcal S_p(f)[h]
 =p\sum_{z\in B}m(z)
 \partial_{\nu,p}(H_pf)(z)h(z).
\]
If $f$ is a critical point of its restriction to $\sphere_{p,\delta\Omega}$, then $u_f:=H_pf$ satisfies
\begin{equation}\label{eq:p-steklov-problem}
 \begin{cases}
  \Delta_p^\Omega u_f(x)=0,
      &x\in\Omega,\\[1mm]
  \partial_{\nu,p}u_f(z)
      =\tau|f(z)|^{p-2}f(z),
      &z\in {\delta\Omega},
 \end{cases}
\end{equation}
where $\tau=\mathcal S_p(f)$.
This is the discrete $p$-Steklov problem studied in
\cite[Section~6]{HuaWang2026}. For $p=2$, \eqref{eq:p-steklov-problem} is the Dirichlet-to-Neumann eigenvalue problem;
see \cite[Section~5]{HuaMunchWang}.

Define the variational $p$-Steklov values by
\begin{equation}\label{eq:steklov-minmax}
 \tau_{j,p}(\Omega):=
 \inf_{\substack{
  \mathcal A\subset\sphere_{p,B}\ \mathrm{compact},
  \ \mathcal A=-\mathcal A\\
  \gen(\mathcal A)\ge j}}
 \ \sup_{f\in\mathcal A}\mathcal S_p(f),
 \qquad 1\le j\le|{\delta\Omega}|.
\end{equation}
For $p=2$, these are the eigenvalues of the discrete Dirichlet-to-Neumann operator, ordered with multiplicity; see \cite[Section~5]{HuaMunchWang}.

Zero energy forces equal values at the endpoints of every edge of $G_\Omega$.
Since $G_\Omega$ is connected, $\mathcal S_p(f)=0$ if and only if $f$ is constant.
In particular, $\tau_{1,p}(\Omega)=0$.

Suppose that $|{\delta\Omega}|\ge2$, and set
\[
 K:=\left\{f\in\sphere_{p,\delta\Omega}: \sum_{z\in \delta\Omega}m(z)f(z)=0\right\}.
\]
The set $K$ is compact and contains no constant functions. Hence
\[
 a:=\min_{f\in K}\mathcal S_p(f)>0.
\]
Every symmetric family $\mathcal A\subset\sphere_{p,B}$ with $\gen(\mathcal A)\ge2$ meets $K$. Otherwise, the map
\[
 f\longmapsto\sum_{z\in {\delta\Omega}}m(z)f(z)
\]
would be a continuous odd map from $\mathcal A$ to $\R\setminus\{0\}$.
This would imply $\gen(\mathcal A)\le1$. Thus $\tau_{2,p}(\Omega)\ge a>0$.

If $|\delta\Omega|\ge2$, the second genus value admits the characterization
\[
 \tau_{2,p}(\Omega)
 =
 \inf_{\substack{f:\delta\Omega\to\R\\
                  f\ \mathrm{nonconstant}}}
 \frac{\mathcal S_p(f)}
 {\displaystyle\min_{c\in\R}
  \|f-c\|_{p,\delta\Omega}^{p}}.
\]
Indeed, every admissible set of genus at least two contains a function $f$ satisfying
\[
\sum_{z\in\delta\Omega}m(z)|f(z)|^{p-2}f(z)=0.
\]
For this function $f$, the minimun in the denominator is attained at $c=0$, giving one inequality. For the reverse inequality, take the unit sphere of $\operatorname{span}\{\mathbf1, f\}$ as a trial set for each nonconstant $f$, and use $\mathcal S_p(af+b\mathbf1)=|a|^p\mathcal S_p(f)$. 
Thus $\tau_{2,p}(\Omega)$ agree with the first nonzero $p$-Steklov eigenvalue defined in \cite[Equation~(20)]{HuaWang2026}. We index the positive variational levels by
\[
\sigma_{k,p}(\Omega):=\tau_{k+1,p}(\Omega), \qquad 1\le k\le|{\delta\Omega}|-1.
\]
These levels need not be distinct.

For the Steklov problem, we introduce the following relative isocapacitary constant.
\begin{definition}\label{def:DS-isocapacity}
For $Y\subset\overline\Omega$, let
\[
\delta_\Omega Y:=\left\{x\in\overline\Omega\setminus Y:\{x,y\}\in E(\Omega,\overline\Omega)  \text{ for some }y\in Y \right\}.
\]
be the exterior vertex boundary of $Y$ in $G_\Omega$. If $Y\cap\delta\Omega\ne\emptyset$, set
\begin{equation}\label{eq:alpha-DS}
\alpha^\Omega_{\mathrm{DS},p}(Y):=\min_{\emptyset\ne P\subset Y\cap\delta\Omega}
\frac{\Cap_p^\Omega(P,\delta_\Omega Y)}{m(P)}.
\end{equation}
If $Y\cap\delta\Omega=\emptyset$, we set $\alpha^\Omega_{\mathrm{DS},p}(Y)=+\infty$.
\end{definition}
The notation $\mathrm{DS}$ reflects the mixed boundary structure: $\delta_\Omega Y$ is the Dirichlet plate, while $Y\cap\delta\Omega$ carries the Steklov mass. The corresponding $j$-way Dirichlet--Steklov $p$-isocapacitary constant is
\begin{equation}\label{eq:GammaS}
\Gamma^S_{j,p}(\Omega):=\min_{\substack{Y_1,\ldots,Y_j\subset\overline\Omega\\
Y_i\cap \delta \Omega\ne\emptyset,\\
Y_i\cap Y_\ell=\emptyset\ (1\le i<\ell\le j)}}\max_{1\le i\le j}
\alpha^\Omega_{\mathrm{DS},p}(Y_i).
\end{equation}
For $p=2$, the local and multiway quantities reduce to those in \cite[Lemma~5.4, and Section~6]{HuaMunchWang}.

The following localized coarea estimate is the only local capacitary input needed below. It is a localized form of the coarea argument in \cite[alternative proof of Theorem~1.7]{HuaWang2026}; its analytic ingredient is \cite[Lemma~3.2]{HuaWang2026}.

\begin{lemma}\label{lem:localized-DS-coarea}
Let $g:\overline\Omega\to\R$ satisfy $\|g\|_{p,B}>0$, and put
\[
 Y_g:=\{x\in\overline\Omega:g(x)\ne0\}.
\]
Then
\begin{equation}\label{eq:localized-DS-coarea}
 \alpha^\Omega_{\mathrm{DS},p}(Y_g)
 \le 2^pC_p\,
 \frac{\mathcal E_p^\Omega(g)}{\|g\|_{p,\delta\Omega}^p}.
\end{equation}
\end{lemma}

\begin{proof}
Apply Lemma~3.2 in \cite{HuaWang2026} on $G_\Omega$ to $|g|$ and use $\mathcal E_p^\Omega(|g|)\le\mathcal E_p^\Omega(g)$. Relabeling
$|g|$ as $g$, we may assume that $g\ge0$. For $t>0$, set
\[
 M_t:=\{x\in\overline\Omega:g(x)\ge t\},
 \qquad
 P_t:=M_{2t}\cap \delta\Omega.
\]
Here and below $M_t^c:=\overline\Omega\setminus M_t$. Since $g$ vanishes on $\overline\Omega\setminus Y_g$,
\[
 P_t\subset M_{2t}\cap Y_g\cap B,
 \qquad
 \delta_\Omega Y_g\subset M_t^c.
\]
If $P_t\ne\emptyset$, monotonicity of capacity in both plates gives
\[
 \Cap_p^\Omega(M_{2t},M_t^c)
 \ge \Cap_p^\Omega(P_t,\delta_\Omega Y_g)
 \ge \alpha^\Omega_{\mathrm{DS},p}(Y_g)m(P_t).
\]
The same inequality is trivial when $P_t=\emptyset$. Applying the coarea estimate \cite[Lemma~3.2]{HuaWang2026}, we obtain 
\begin{align*}
 C_p\mathcal E_p^\Omega(g)
 &\ge \int_0^\infty
       \Cap_p^\Omega(M_{2t},M_t^c)\,p t^{p-1}\,dt\\
 &\ge \alpha^\Omega_{\mathrm{DS},p}(Y_g)
       \int_0^\infty m(P_t)\,p t^{p-1}\,dt\\
 &=2^{-p}\alpha^\Omega_{\mathrm{DS},p}(Y_g)
       \|g\|_{p,\delta\Omega}^p.
\end{align*}
This proves \eqref{eq:localized-DS-coarea}.
\end{proof}

For the Steklov upper bound, we use disjoint capacitary potentials to construct a trial set for the genus min--max principle.

\begin{lemma}\label{lem:steklov-capacity-upper}
For $1\le j\le|\delta\Omega|$,
\begin{equation}\label{eq:steklov-capacity-upper}
 \tau_{j,p}(\Omega)
 \le 2^{p-1}\Gamma^S_{j,p}(\Omega).
\end{equation}
\end{lemma}

\begin{proof} 
Fix an admissible family $Y_1,\ldots,Y_j$ in \eqref{eq:GammaS}. For each $i$, choose a nonempty set $P_i\subset Y_i\cap B$ attaining the minimum in \eqref{eq:alpha-DS}. Thus
\[
\alpha^\Omega_{\mathrm{DS},p}(Y_i)
= \frac{\Cap_p^\Omega(P_i,\delta_\Omega Y_i)}{m(P_i)}.
\]
Let $v_i$ be a capacitary potential for $\Cap_p^\Omega(P_i,\delta_\Omega Y_i)$, and put $\widehat v_i=v_i\mathbf1_{Y_i}$. Since $v_i=0$ on $\delta_\Omega Y_i$, 
\[
\mathcal{E}_p^\Omega(\widehat v_i)\leq \mathcal{E}_p^\Omega(v_i).
\]
Define
\[
u_i:=\frac{\widehat v_i}{\|\widehat v_i\|_{p,\delta\Omega}},
\qquad
\varphi_i:=u_i|_{\delta\Omega}.
\]
Since $\widehat v_i=1$ on $P_i$, so
\begin{equation}\label{eq:capacity-test-energy}
\mathcal E_p^\Omega(u_i)
=\frac{\mathcal{E}_p^\Omega(\widehat v_i)}{\|\widehat v_i\|^p_{p,\delta\Omega}}\leq \frac{\mathcal{E}_p^\Omega(v_i)}{m(P_i)}=\frac{\Cap_p^\Omega(P_i,\delta_\Omega Y_i)}{m(P_i)}
=\alpha^\Omega_{\mathrm{DS},p}(Y_i).
\end{equation}

The boundary supports of  $\varphi_1,\ldots,\varphi_j$ are pairwise disjoint and $\|\varphi_i\|_{p,\delta\Omega}=1$. Hence
\[
\mathcal A:=\left\{\sum_{i=1}^j a_i\varphi_i:\sum_{i=1}^j|a_i|^p=1\right\}\subset \sphere_{p,\delta\Omega}.
\]
The coefficient map is an odd homeomorphism from the unit sphere of $\ell^p_j$ onto $\mathcal A$. Thus $\mathcal{A}$ is compact and symmetry, with $\gen(\mathcal A)=j$. 

For $f=\sum_i a_i\varphi_i$, the function $\sum_i a_i u_i$ has trace $f$. The minimizing property of $H_pf$ and  \eqref{eq:capacity-test-energy} give
\begin{align*}
\mathcal S_p(f)
&\le \mathcal E_p^\Omega\left(\sum_{i=1}^j a_i u_i\right) \le 2^{p-1}\sum_{i=1}^j|a_i|^p
\mathcal E_p^\Omega(u_i)\\
&\le 2^{p-1}\max_{1\le i\le j}\alpha^\Omega_{\mathrm{DS},p}(Y_i).
\end{align*}
The second inequality uses the disjointness of the $Y_i$: on each edge $\{x,y\}$,
at most two differences $u_i(x)-u_i(y)$ are nonzero. The genus min--max and the minimum over all admissible families prove \eqref{eq:steklov-capacity-upper}.
\end{proof}

\begin{proof}[Proof of Theorem~\ref{thm:intro-steklov}]
Put $B:=\delta\Omega$ and fix integers $j,d$ satisfying
\[
1\le j\le|B|, \qquad d\in\{j,\lfloor3j/2\rfloor\}, \qquad d\le|B|.
\]
Fix $\varepsilon>0$. By \eqref{eq:steklov-minmax}, choose a compact symmetric family $\mathcal A\subset\sphere_{p,B}$ such that
\[
\gen(\mathcal A)\ge d,\qquad \sup_{f\in\mathcal A}\mathcal S_p(f) \leq\tau_{d,p}(\Omega)+\varepsilon.
\]
Since $M^B_{p,2}$ is an odd homeomorphism. Proposition~\ref{prop:genus-properties} gives 
\[
\gen\left(M^B_{p,2}(\mathcal A)\right)=\gen(\mathcal A)\ge d.
\]
By Lemma~\ref{lem:orthogonal-selection}, choose vectors $h_1,\ldots,h_d\in M^B_{p,2}(\mathcal A)$ orthonormal in $\ell^2(B,m)$. Set
\[
f_\ell:=(M^B_{p,2})^{-1}h_\ell\in\mathcal A,\qquad F_\ell:=H_pf_\ell,
\qquad 1\leq \ell \leq d.
\]
Since $F_\ell|_B=f_\ell$, we have
\[
 h_\ell(z)
 =\sgn(F_\ell(z))|F_\ell(z)|^{p/2}
 \qquad(z\in B).
\]
The minimizing property of $H_p$ gives 
\[
\sum_{\ell=1}^d\mathcal E_p^\Omega(F_\ell)=\sum_{\ell=1}^d\mathcal S_p(f_\ell)\le d\left(\tau_{d,p}(\Omega)+\varepsilon\right).
\]

Apply Proposition~\ref{prop:localization} with $W=B$, with $j$ in place of $k$, and with 
\[
\Lambda=\tau_{d,p}(\Omega)+\varepsilon.
\]
We obtain nonnegative functions $g_1,\ldots,g_j: \overline\Omega\to \mathbb R$ with pairwise disjoint supports satisfying 
\[
\|g_i\|_{p,B}=1
\qquad(1\le i\le j),\qquad
\max_{1\le i\le j}\mathcal E_p^\Omega(g_i)
\le C_0(p)\left(\tau_{d,p}(\Omega)+\varepsilon\right)
\begin{cases}
j^{\beta_p},&d=j,\\
j^p, &j\ge2,\ d=\lfloor3j/2\rfloor.
\end{cases}
\]

Let $Y_i:=\supp g_i$. These sets are pairwise disjoint, and $\|g_i\|_{p,B}=1$ ensures
$Y_i\cap B\ne\emptyset$. Thus they form an admissible family in \eqref{eq:GammaS}.
Lemma~\ref{lem:localized-DS-coarea} gives
\begin{align*}
\Gamma^S_{j,p}(\Omega)
&\le\max_{1\le i\le j}\alpha^\Omega_{\mathrm{DS},p}(Y_i)\\
&\le2^pC_p\max_{1\le i\le j}\frac{\mathcal E_p^\Omega(g_i)}{\|g_i\|_{p,B}^p}\\
&=2^pC_p\max_{1\le i\le j}\mathcal E_p^\Omega(g_i).
\end{align*}
Set $C_1(p):=2^pC_pC_0(p)$.
Combining the preceding estimates and letting
$\varepsilon\downarrow0$, we obtain
\[
 \Gamma^S_{j,p}(\Omega)
 \le C_1(p)
 \begin{cases}
  j^{\beta_p}\tau_{j,p}(\Omega),&d=j,\\
  j^p\tau_{\lfloor3j/2\rfloor,p}(\Omega),&j\ge2,\ d=\lfloor3j/2\rfloor.
 \end{cases}
\]

For $1\le k\le|B|-1$, take $j=k+1$ and $d=j$.
Since $\sigma_{k,p}(\Omega)=\tau_{k+1,p}(\Omega)$,
\[
 C_1(p)^{-1}(k+1)^{-\beta_p}
 \Gamma^S_{k+1,p}(\Omega)
 \le\sigma_{k,p}(\Omega).
\]
Lemma~\ref{lem:steklov-capacity-upper} gives
\[
 \sigma_{k,p}(\Omega)
 =\tau_{k+1,p}(\Omega)
 \le2^{p-1}\Gamma^S_{k+1,p}(\Omega).
\]
This proves \eqref{eq:intro-steklov}.

Finally, for $j\ge2$, take $d=\lfloor3j/2\rfloor$ to obtain
\[
 \Gamma^S_{j,p}(\Omega)
 \le C_1(p)j^p\tau_{\lfloor3j/2\rfloor,p}(\Omega)
 \qquad(\lfloor3j/2\rfloor\le|B|).
\]
For $j=1$, both sides vanish. Indeed, $\tau_{1,p}(\Omega)=0$ and taking $Y_1=\overline\Omega$ gives $\delta_\Omega Y_1=\emptyset$, hence $\Gamma^S_{1,p}(\Omega)=0$. This proves \eqref{eq:intro-steklov-over}.
\end{proof}

\section*{Acknowledgments}
The authors thank Professor Bobo Hua for his guidance and constant support. L.~W. is supported by NSFC, no.~12371052, and the Fujian Alliance of Mathematics, no.~2024SXLMMS01. T.~W. is partially supported by the National Key R\&D Program of China, no.~2025YFA1017500.

\section*{Declarations}

\noindent\textbf{Conflict of Interest}\ \ The authors declare that they have no conflict of interest.

\medskip
\noindent\textbf{Data Availability}\ \  
No datasets were generated or analyzed in this study. 

\medskip
\noindent\textbf{AI assistance statement}\ \  The authors used OpenAI's ChatGPT to assist with mathematical exploration,  symbolic checking and manuscript editing. All mathematical statements and proofs were given by the authors, who take full responsibility for the content and accuracy of the article.

\bibliographystyle{plain}
\bibliography{Reference}

\end{document}